\documentclass[11pt]{article}

\usepackage[a4paper, total={6in, 8in}]{geometry}
\usepackage{url}
\usepackage{graphicx,wrapfig,lipsum}
\usepackage[charter]{mathdesign}
\usepackage[T1]{fontenc}

\usepackage{caption}
\usepackage{amsmath,amsthm,amsfonts}
\usepackage{faktor}
\usepackage{tikz}
\usepackage{tikz-cd}
\usepackage{enumitem}
\usepackage{mathtools}
\usepackage{comment}

\usepackage{authblk}
\makeatletter
\title{On residual nilpotency and residual $p$-finiteness of graphs of groups with finite abelian vertex groups}
\author{V. Metaftsis} 
\author{D. Tsipa}
\author{D. Vardakostas} 

\affil[ ]{Department of Mathematics, University of the Aegean, Karlovassi, 832 00 Samos, Greece}
\affil[ ]{vmet@aegean.gr, dtsipa@aegean.gr, mathd23004@math.aegean.gr}
\date{}

\usepackage[overload]{empheq}
\theoremstyle{plain} 
\newtheorem{theorem}{Theorem}[section]
\newtheorem{corollary}[theorem]{Corollary}
\newtheorem{lemma}[theorem]{Lemma}
\newtheorem*{lemma*}{Lemma}
\newtheorem*{theorem*}{Theorem}
\newtheorem*{corollary*}{Corollary}
\newtheorem{proposition}[theorem]{Proposition}
\newtheorem*{proposition*}{Proposition}
\theoremstyle{definition}
\newtheorem{definition}[theorem]{Definition}

\newtheorem*{example*}{Example}    
\newtheorem{remark}[theorem]{Remark}
\newtheorem*{remark*}{Remark}

\newcommand{\N}{\mathbb{N}}
\newcommand{\Z}{\mathbb{Z}}

\newcommand{\om}{\omega}
\newcommand{\g}{\gamma}

\def\k{\kappa}
\def\l{\lambda}

\def\<{\langle}
\def\>{\rangle}

\begin{document}
		\maketitle
	\vspace{-5
		mm}
\begin{abstract}
	We study residual nilpotency and residual \(p\)-finiteness of fundamental groups of finite graphs of groups with finite abelian vertex groups. We describe the intersection \(\gamma_\omega(G)\) of the lower central series by combining computations on the primary components with commutators of elements of coprime orders. For finite abelian \(p\)-groups, the computation reduces to a descending sequence of subgroups in the abelian pushout along a spanning tree. These results yield criteria for residual nilpotency and residual \(p\)-finiteness, extending earlier results on HNN-extensions.
\end{abstract}

	\section{Introduction}

Residual properties of graphs of groups depend both on the vertex groups
and on the way the edge groups are embedded. Even when all vertex groups
are finite abelian, the attaching maps can obstruct residual nilpotency
and residual $p$-finiteness. Our aim is to describe these obstructions by
computing the corresponding residual subgroups.

 Let $G$ be a group. We say that $G$  is residually a $\mathcal{X}$ group if for every element $1 \neq g \in G$ there is a homomorphism $f$ from $G$ to a group with the  property $\mathcal{X}$ such that $f(g)$ is not trivial. 
 
For elements $a,b$ of $G$, we write $[a,b]$ for the commutator of $a$ and $b$, that is $[a,b]=aba^{-1}b^{-1}$. For subgroups $A$ and $B$ of $G$ we write $[A,B]=\langle [a,b]\hspace{1mm}:\hspace{1mm}a\in A, b\in B\rangle$. For a positive integer $i$, let $\g_{i}(G)$ be the $i-$th term of the lower central series of $G$. We denote by $\gamma_{\omega}(G)$ the intersection of all terms of the lower central series of $G$, that is $\gamma_{\omega}(G)=\bigcap\limits_{i\geq 1} \g_{i}(G)$. \vspace*{-2mm}A group $G$ is  residually nilpotent if and only if $\gamma_{\omega}(G)$ is trivial.

We denote the intersection of all finite index normal subgroups of $G$ with index some power of a prime number $p$ by $(N_{p})_\omega(G)$. A group is a residually finite $p$-group if and only if $(N_{p})_\omega(G)$ is trivial. 

Residual properties of HNN-extensions with abelian base groups were
studied by Raptis and Varsos in \cite{rv,RV}. For finite abelian
$p$-groups, Aschenbrenner and Friedl \cite[Theorem~5.4]{AF} gave a
criterion in terms of the automorphism induced on the core of the
HNN-extension. Varsos \cite{Varsos} studies residual nilpotency of
fundamental groups of graphs of groups, including reductions from finite
vertex groups to their primary components. These results provide the
background for our computations for multiple HNN-extensions and general
finite graphs of finite abelian groups.

Our method is also related to the filtration approach to residual
$p$-finiteness. Aschenbrenner and Friedl
\cite[Corollary~2.14]{AF2013} give a criterion, in terms of compatible
chief filtrations, for embedding a finite $p$-group into a finite
$p$-group in which each of a given family of partial automorphisms is
induced by conjugation. Their construction of tree fibre sums and partial
abelianization \cite[Sections~3.2.1--3.2.2]{AF2013} associates a multiple
HNN-extension to a graph of abelian groups. Lemma~3.22 of that work gives
an implication from the residual property of the partial abelianization
to that of the original fundamental group, and the authors ask whether
the converse holds in general. Proposition~\ref{prop:general-graph-residually-p}
establishes this converse for residual $p$-finiteness when the graph is
finite and its vertex groups are finite abelian $p$-groups.
Wilkes \cite{Wilkes} gives a
criterion for residual $p$-finiteness of graphs of finite $p$-groups in
terms of compatible chief series.

For finite abelian $p$-groups, we use a descending sequence $D_n$ in the
abelian base group, generated at each step by the differences
$\varphi_j(a)a^{-1}$ of the attaching maps. Proposition~\ref{multiple}
characterizes residual $p$-finiteness by termination of this sequence.
For a general graph, we apply the same construction to the abelian
pushout along a spanning tree. Corollary~\ref{cor:general-graph-residually-p},
which combines Proposition~\ref{prop:general-graph-residually-p} with \cite[Lemma~3.22]{AF2013},
establishes the equivalence of residual $p$-finiteness for the original
group and its associated multiple HNN-extension.
Theorem~\ref{thm:graph-p-residual} then expresses $(N_p)_\omega(G)$ as the
normal closure of the vertex subgroups determined by the stabilized
subgroup $D_\infty$. For arbitrary finite abelian vertex groups, we
combine these primary computations with mixed-prime commutators to
describe $\gamma_\omega(G)$ in Theorem~\ref{thm:graph-abelian-residual}.

The common-prime restriction in our multiple-HNN residual-nilpotency
criterion also has precedents. Sokolov \cite{Sokolov2018} proves that, when
all associated subgroups are properly contained in a locally nilpotent
subgroup of the base group, residual nilpotency forces them to be
$p'$-isolated for one common prime $p$. A subgroup $A$ of a group $K$
is called \emph{$p'$-isolated} if, for every $x\in K$ and every prime
$\ell\neq p$, the inclusion $x^\ell\in A$ implies $x\in A$.
For finite abelian $K$, this is equivalent to $[K:A]$ being a power of
$p$. Kuvaev \cite{Kuvaev2019} obtains a related necessary condition for
graphs of groups whose vertex groups locally satisfy a nontrivial
identity, with proper edge embeddings and edge index greater than $2$
at at least one endpoint of each edge. Under these hypotheses, local
residual nilpotency forces all edge subgroups to be $p'$-isolated for a
common prime. Our computations complement such necessary conditions by
giving explicit descriptions of residual subgroups and, for multiple
HNN-extensions, the criterion in
Corollary~\ref{thm:multiple-abelian-residually-nilpotent}.

There is a further connection with conjugacy separability. Toinet
\cite[Theorem~4.2 and Remark~4.4]{Toinet2013} shows that, for fundamental
groups of finite graphs of finite $p$-groups, residual $p$-finiteness is
equivalent to conjugacy $p$-separability, that is, nonconjugate elements can be
distinguished in finite $p$-group quotients. Consequently, our residual
$p$-finiteness criteria in Section~\ref{sec:finite-abelian-p} also
characterize conjugacy $p$-separability in that setting.

The following result relates the residual subgroups defined above; see
\cite{KMP} for a proof.

	\begin{lemma}\label{bounds}
		Let $G$ be a finitely generated group. Then $\gamma_{\omega}(G)\le (N_{p})_{\omega}(G)$.

		Moreover,   $\bigcap\limits_{p\ {\rm prime}}(N_{p})_{\omega}(G)= \gamma_{\omega}(G)$. 	
	\end{lemma}
	Let $\Gamma$ be a finite graph. We denote the set of vertices and the set of edges of $\Gamma$ with $V(\Gamma)$ and $E(\Gamma)$ respectively. We denote the inverse of an edge $e\in E(\Gamma)$ with $\bar{e}$ and the initial and terminal vertices of $e$ by $\alpha(e)$ and $\omega(e)$ respectively. It is obvious that $\alpha(e)=\omega(\bar{e})$ for every $e\in E(\Gamma)$.
	\begin{definition}
		A\emph{ graph of groups} $(\mathcal{G},\Gamma)$ consists of a connected graph $\Gamma$, a vertex group $G_{v}$ for each vertex $v\in V(\Gamma)$, an edge group $G_{e}$ for each edge $e\in E(\Gamma)$, and monomorphisms $$\{f_{\alpha(e)}:G_{e}\to G_{\alpha(e)} | e\in E(\Gamma)\}.$$ We require in addition that $G_{e}=G_{\bar{e}}$.
	\end{definition}
	\begin{remark}
		For an edge $e\in E(\Gamma)$, instead of the monomorphism $f_{\alpha(e)}:G_{e}\to G_{\alpha(e)}$ we sometimes use the monomorphism $f_{\omega(e)}:G_{e}\to G_{\omega(e)}$ defined by $f_{\omega(e)}=f_{\alpha(\bar{e})}$.
	\end{remark}
	Denote by $F(\mathcal{G},\Gamma)$ the factor group of the free product of all groups $G_{v}$, $v\in V(\Gamma)$ and the free group $E$ with basis $\{t_{e} | e\in E(\Gamma)\}$ by the normal closure of the subset $\{t_{e}f_{\alpha(e)}(g)t_{e}^{-1}(f_{\omega(e)}(g))^{-1}\}\cup  \{t_{e}\cdot t_{\bar{e}}\}$, where $e\in E(\Gamma), g\in G_{e}$. Notice that $F({\cal G},\Gamma)$ is an HNN-extension of $*G_v$ with one stable letter for every edge pair. Also notice that any path in $\Gamma$ can be regarded as an element of $E$ and hence an element of $F({\cal G}, \Gamma)$. The group $F({\cal G},\Gamma)$ is called the \emph{path group} of the graph of groups.
	\begin{definition}
		Let $(\mathcal{G},\Gamma)$ be a graph of groups and let $P$ be a vertex of the graph $\Gamma$. The \emph{fundamental group $\pi_{1}(\mathcal{G},\Gamma,P)$ of the graph of groups $(\mathcal{G},\Gamma)$ with respect to the vertex $P$ }is the subgroup of the group $F(\mathcal{G},\Gamma)$ consisting of all elements of the form $g_0t_{e_1}^{-1}g_1t_{e_2}^{-1}\cdots t_{e_n}^{-1}g_n$, where $e_{1}e_{2}\dots e_{n}$ is a closed path in $\Gamma$ with initial and terminal vertex $P$, $g_{0}\in G_{P}$, $g_{i}\in G_{\omega(e_{i})}$, for all $i=1,\dots,n$.
	\end{definition}
	\begin{definition}
		Let $(\mathcal{G},\Gamma)$ be a graph of groups and let $T$ be a spanning tree of the graph $\Gamma$. The \emph{fundamental group $\pi_{1}(\mathcal{G},\Gamma,T)$ of the graph of groups $(\mathcal{G},\Gamma)$ with respect to the subtree $T$} is the factor group of $F(\mathcal{G},\Gamma)$ by the normal closure of the set of elements $t_{e}$, $e\in E(T)$.
	\end{definition}

	The above two definitions yield isomorphic groups.
	\begin{theorem}
		The fundamental groups $\pi_{1}(\mathcal{G},\Gamma
		,P)$ and $\pi_{1}(\mathcal{G},\Gamma,T)$ are isomorphic for any choice of the vertex $P$ and any choice of spanning tree $T$ in the graph $\Gamma$.
	\end{theorem}
	\begin{proof}
		For the proof of this Theorem see \cite{Bog} or \cite{Serre}.
	\end{proof}
	The isomorphism class of these groups is denoted by $\pi_{1}(\mathcal{G},\Gamma)$.
	\begin{remark}
		It is easy to see that if  $\Gamma$ is a segment then $\pi_{1}(\mathcal{G},\Gamma)$ is isomorphic to the free product of the two groups associated to the vertices of $\Gamma$ amalgamated over the subgroups $f_{\alpha(e)}(G_{e})$ and $f_{\omega(e)}(G_{e})$, where $G_{e}$ is the group associated to the single edge $e$ of $\Gamma$. \par If $\Gamma$ is a loop then $\pi_{1}(\mathcal{G},\Gamma)$ is isomorphic to the HNN-extension with base the group $G_{P}$, where $P$ is the single vertex of $\Gamma$, and associated subgroups  $f_{\alpha(e)}(G_{e})$ and $f_{\omega(e)}(G_{e})$, where $G_{e}$ is again the group associated to the single edge $e$ of $\Gamma$. \par For a general graph of groups $({\mathcal{G},\Gamma})$ the fundamental group  $\pi_{1}(\mathcal{G},\Gamma)$  can be obtained from the fundamental group $\pi_{1}(\mathcal{G}_T,T)$ of the tree of groups $(\mathcal{G}_T,T)$ obtained by restricting $(\mathcal{G},\Gamma)$ to a spanning tree $T$ of $\Gamma$ by consecutive applications of HNN-extensions (the number of which is equal to the number of pairs of mutually inverse edges of $\Gamma$ not lying in the tree $T$), while the group $\pi_{1}(\mathcal{G}_T,T)$ can be obtained from the fundamental group of a segment of groups by successive applications of the construction of an amalgamated product.  
	\end{remark}
	Throughout this paper, all graphs of groups are assumed to be finite and connected.
	\section{Preliminaries}\label{sec:prelim}
Let ($\mathcal{G}$,$\Gamma$) be a finite graph of groups whose vertex groups are finite $p$-groups and let $G=\pi_{1}(\mathcal{G},\Gamma)$ be its fundamental group. Then $G$ is residually nilpotent if and only if $G$ is a residually finite $p$-group [see \cite{Varsos}]. In order to check whether such a group is a residually finite $p$-group one can use Wilkes' theorem \cite{Wilkes}, which in the case where the graph $\Gamma$ is finite can be stated as follows.
\begin{theorem}\label{Wilkes}

	Let $(\mathcal{G}, \Gamma)$ be a graph of groups with finite $p$-group vertex groups, and let $G=\pi_{1}(\mathcal{G},\Gamma)$ be its fundamental group. Then $G$ is a residually finite $p$-group if and only if there is a chief series $(G_x^{(\k)})_{\k\geq 0}$ of $G_x$ for each $x \in V(\Gamma)\cup E(\Gamma)$, such that the following two properties hold.
	\begin{itemize}
		\item[(I)] For each $e \in E(\Gamma)$, we have $f_{\alpha(e)}(G_e^{(\k)}) = {f_{\alpha(e)}}(G_e) \cap G_{\alpha(e)}^{(\k)}$ and ${f_{\omega(e)}}(G_e^{(\k)}) = {f_{\omega(e)}}(G_e) \cap G_{\omega(e)}^{(\k)}$ for all $\k\geq 0$.
		\item[(II)] For each $\k\geq 0$ there exists a family of injections $\phi_x^{(\k)} : \gamma^{(\k)}(G_x) \hookrightarrow \mathbb{Z}_p$ ($x \in V(\Gamma)\cup E(\Gamma)$) such that the diagrams
		\[
		\begin{tikzcd}[column sep=small]
			\gamma^{(\k)}(G_e) \arrow[rr, "f_{\alpha(e)}"] \arrow[dr, hook] & & \gamma^{(\k)}(G_{\alpha{(e)}}) \arrow[dl, hook] \\
			& \mathbb{Z}_p &
		\end{tikzcd}
		\qquad\text{and}\qquad
		\begin{tikzcd}[column sep=small]
			\gamma^{(\k)}(G_e) \arrow[rr, "f_{\omega(e)}"] \arrow[dr, hook] & & \gamma^{(\k)}(G_{\omega{(e)}}) \arrow[dl, hook] \\
			& \mathbb{Z}_p &
		\end{tikzcd}
		\]
		commute for all $e \in E(\Gamma)$, where $\gamma^{(\k)}(G_x)={G_x}^{(\k)}/{G_x}^{(\k+1)}$ for all $x \in V(\Gamma)\cup E(\Gamma)$ and $\mathbb{Z}_p$ denotes the cyclic group of order $p$.
	\end{itemize}
\end{theorem}
\vspace{2mm}

\hspace{-5mm}We note here that a \textit{chief series} for a finite $p$-group $P$ is a sequence
\[
P = P^{(0)} \geq P^{(1)} \geq \dots \geq P^{(\k)} \geq \dots
\]
of normal subgroups of $P$ such that each successive quotient
$\gamma^{(\k)}(P) = P^{(\k)}/P^{(\k+1)}$
is either trivial or of order $p$ and such that $P^{(n)} = 1$ for some $n$. 
\vspace{2mm}
\begin{remark}\label{rem:Wilkes-tree}
	If the graph $\Gamma$ is a tree then it is sufficient to only check Condition (I) of Theorem~\ref{Wilkes}.
\end{remark}
The following criterion is the finite-$p$ specialization
of \cite[Lemma~3.3]{AF2013}.
\begin{lemma}\label{lem:vertex-injective}
	Let $(\mathcal G,\Gamma)$ be a finite graph of groups whose vertex groups are finite $p$-groups, and let $G=\pi_1(\mathcal G,\Gamma)$. Then $G$ is a residually finite $p$-group if and only if there is a homomorphism from $G$ to a finite $p$-group whose restriction to every vertex group is injective.
\end{lemma}
\begin{lemma}\label{lem:quotient-graph}
	Let $(\mathcal G,\Gamma)$ be a graph of groups, let $T$ be a spanning tree of $\Gamma$ and let $G=\pi_1(\mathcal G,\Gamma,T)$. Suppose that   $K_v\triangleleft G_v, v\in V(\Gamma)$,  are normal subgroups such that
	\[
	f_{\alpha(e)}^{-1}(K_{\alpha(e)})=f_{\omega(e)}^{-1}(K_{\omega(e)})  ,  e\in E(\Gamma) ,
	\]
	and denote this common subgroup of $G_e$ by $K_e$. Then the groups $G_v/K_v$ and $G_e/K_e$, together with the induced monomorphisms, form a graph of groups $(\overline{\mathcal G},\Gamma)$, and the natural epimorphism $G\to\pi_1(\overline{\mathcal G},\Gamma,T)$ has kernel $\bigl(\bigcup_{v\in V(\Gamma)}K_v\bigr)^G$. In particular, $G_v\cap\bigl(\bigcup_{u\in V(\Gamma)}K_u\bigr)^G=K_v$ for every vertex $v$.

	Moreover, if $N$ is a normal subgroup of $G$, then the subgroups $K_v=G_v\cap N$ satisfy the above condition.
\end{lemma}
\begin{proof}
	The induced map $G_e/K_e\to G_{\alpha(e)}/K_{\alpha(e)}$ is injective because $K_e=f_{\alpha(e)}^{-1}(K_{\alpha(e)})$, and similarly at $\omega(e)$. Comparing the defining presentations, $\pi_1(\overline{\mathcal G},\Gamma,T)$ is obtained from $G$ by adding the elements of the subgroups $K_v$ as relators, which gives the assertion about the kernel. Since each vertex group $G_v/K_v$ embeds in $\pi_1(\overline{\mathcal G},\Gamma,T)$, we obtain $G_v\cap\bigl(\bigcup_{u}K_u\bigr)^G=K_v$.

	Finally, let   $N\triangleleft G$  and $c\in G_e$. The edge relation $t_ef_{\alpha(e)}(c)t_e^{-1}=f_{\omega(e)}(c)$  shows that $f_{\alpha(e)}(c)\in N$ if and only if $f_{\omega(e)}(c)\in N$.
\end{proof}
In \cite{MT2} we proved the following.
	\begin{lemma}\label{Lemma2}
		Let $G$ be a group and $a,b\in G$ such that  $a^{k}= b^{l}$, for some $k,l\in \mathbb{Z}$. If $\k,\l$ are divisors of $k$ and $l$ respectively with $k=\k s$,  $l=\l r$  and $\gcd(\k,\l)=1$ then $[a^{s},b^{r}]\in \gamma_{\omega}(G)$.
	\end{lemma}
As a consequence, we obtain the following corollary.
\begin{corollary}\label{coprime}
		Let $G$ be a group and $a,b\in G$ with finite coprime orders. Then $[a,b]\in \gamma_{\omega}(G)$.
	\end{corollary}

\section{Graphs of finite abelian $p$-groups}\label{sec:finite-abelian-p}
		\subsection{Single and multiple HNN-extensions}
		We first consider the case of a single HNN-extension and then pass to multiple HNN-extensions. Let $p$ be a prime and consider the HNN-extension 
		$$G=\<K,t\hspace{1mm}|\hspace{1mm}tAt^{-1}=B\>$$
		of $K$, where  $K$ is a finite abelian $p$-group and $A$, $B$ are isomorphic subgroups of $K$ under an isomorphism $\varphi$.
		We define the \textit{core} of $G$ as follows. 

		Let $H_{0}=A\cap B$ and inductively $H_{i+1}=\varphi^{-1}(H_{i})\cap H_{i}\cap \varphi(H_{i})$ and then let $H=\bigcap\limits_{i=1}^{\infty} H_{i}$. Notice that $\varphi$ restricts to an automorphism of $H$. In fact $H$ is the largest subgroup of $K$ that gets mapped onto itself by $\varphi$. The group $H$ can be defined in any HNN-extension and was introduced by Raptis and Varsos in \cite{rv,RV} while it had previously been employed in \cite{Hic}. The name \textit{core} is due to Aschenbrenner and Friedl in \cite{AF} and derives from the fact that $H=\bigcap\limits_{i\in\Z} t^{i}Kt^{-i}$; so if $K$  is abelian then $H$ is indeed the core of $K$ in $G$ (the largest normal subgroup of $G$ contained in $K$). 

		The following theorem is due to Raptis and Varsos [see \cite{RV}, Theorem 8]. We should note here that the proof appeared  in \cite{RV} relies on the erroneous Lemma 6. However the Theorem holds and the proof can be fixed. Moreover, a different proof of this theorem appears in \cite{AF} by  Aschenbrenner and Friedl [see Theorem 5.4].
		\begin{theorem}\label{primecore}
			Consider the HNN-extension $G$ as described above. Then $G$ is a residually finite $p$-group if and only if the restriction of $\varphi$ to $H$ has order a power of $p$.
		\end{theorem}
		Notice that if the core $H$ is trivial according to the above theorem $G$ is a residually finite $p$-group and thus residually nilpotent. Assume now that $H$ is not trivial and the order of the restriction of $\varphi$ to $H$ is not a power of $p$. In the following Proposition we calculate  $\gamma_{\om}(G)$.
		\begin{proposition}\label{pgroup}
			Consider the HNN-extension $G$ as described above and let $\operatorname{ord}(\varphi\vert_H)=p^{\lambda}\cdot s$, where $\lambda,s\in \N$ and $\gcd(p,s)=1$. If $s\neq 1$ then $\gamma_{\om}(G)$ is the normal closure of the set $\big\{[t^{p^{\l}},h], h\in H\big\}$ in $G$.
		\end{proposition}
		\begin{proof}
			We will first prove that the commutators $[t^{p^{\l}},h], h\in H$ belong to $\gamma_{\om}(G)$. Let $f:$ $G\to P$ be a homomorphism, where $P$ is a finite $p$-group and let us denote by  $\bar{g}$ the image of any $g\in G$ under $f$, i.e.  $f(g)=\bar{g}$. Then, in $P$, the following holds.
			$$\bar{t}^{p^{\lambda}s}\bar{h}\bar{t}^{-p^{\lambda}s}=\bar{h}\Rightarrow \bar{t}^{p^{\lambda}s}=(\bar{h}^{-1}\bar{t}\bar{h})^{p^{\lambda}s} \xRightarrow[]{(p,s)=1} \bar{t}^{p^{\lambda}}=(\bar{h}^{-1}\bar{t}\bar{h})^{p^{\lambda}}\Rightarrow [\bar{t}^{p^{\lambda}},\bar{h}]=1,\hspace{3mm} \textit{for every }\bar{h}\in \bar{H} $$  
			Therefore $[t^{p^{\l}},h]$ belongs to $(N_{p})_{\om}(G)$ for every $h\in H$. But since  $H$ is a subgroup of $K$ which is a finite $p$-group we have that the image of these commutators in any other $q$-group where $q$ prime with $q\neq p$, are trivial and thus they also belong to $(N_{q})_{\om}(G)$. Thus, by Lemma \ref{bounds}  the commutators $[t^{p^{\l}},h], h\in H$ belong to $\gamma_{\om}(G)$.

		 Since $H$ is abelian, the map $h\longmapsto\varphi^{p^\lambda}(h)h^{-1}$ is a homomorphism on $H$. Its image is $N=\langle [t^{p^\lambda},h]\mid h\in H\rangle$; in particular, $N\leq H$. This subgroup is invariant under $\varphi$. Moreover, $K$ centralizes $N$, so $N$ is normal in $G$, and hence $N$ is the normal closure of the set $\big\{[t^{p^{\l}},h], h\in H\big\}$ in $G$. Since $N\leq H=\operatorname{Core}_G(K)$, subgroup correspondence gives $\operatorname{Core}_{G/N}(K/N)=H/N$.

		Let $\tilde{G}$ be the quotient group $G/N$. We need to prove that  $\tilde{G}$  is a residually nilpotent group. Notice that in $\tilde{G}$ the relations $[t^{p^{\l}},h]=1$ are equivalent to the relations $\varphi^{p^{\lambda}}(h)=h$ and thus $\tilde{G}$ can be considered as the HNN-extension
			$$\tilde{G}=\langle \bar{K},t\hspace{1mm}|\hspace{1mm} t(aN)t^{-1}=\bar{\varphi}(aN)\rangle$$
			where $\bar{K}=K/N$ and $\bar{\varphi}$ is the induced map on the cosets. Then the core of $\tilde{G}$ is the subgroup $H/N$ of $K/N$. Moreover, the order of the automorphism that is defined on the core is a power of $p$ since $t^{p^{\lambda}}(hN)t^{-p^{\lambda}}=hN$. Therefore, by Theorem \ref{primecore} we have that $\tilde{G}$ is a residually finite $p$-group and thus residually nilpotent. Hence $\gamma_{\om}(G)\leq N$, and together with the first part of the proof we obtain $\gamma_{\om}(G)=N$.
		\end{proof} 
		\vspace{3mm}
 We now pass to multiple HNN-extensions with a finite abelian $p$-group as base group. Such a group is the fundamental group of a finite graph of groups whose vertex groups are finite $p$-groups. For every such group $G$ we have $\gamma_{\omega}(G)=(N_{p})_{\omega}(G)$. Indeed, let $W$ be the normal closure in $G$ of the union of all vertex groups. The quotient $G/W$ is free, as the fundamental group of the underlying graph, and therefore residually a finite $p$-group. It follows that $(N_{p})_{\omega}(G)\leq W$. If $q\neq p$ is a prime, every homomorphism from $G$ to a finite $q$-group kills every vertex group, so $W\leq (N_{q})_{\omega}(G)$. Since $G$ is finitely generated, Lemma~\ref{bounds} gives
\[
(N_{p})_{\omega}(G)\leq \bigcap\limits_{q\ {\rm prime}}(N_{q})_{\omega}(G)=\gamma_{\omega}(G)\leq (N_{p})_{\omega}(G).
\]
In particular, we recover the fact, mentioned at the beginning of Section~\ref{sec:prelim}, that $G$ is residually nilpotent if and only if it is a residually finite $p$-group \cite{Varsos}. In order to check whether such a group is a residually finite $p$-group we will use Theorem \ref{Wilkes}.

\begin{proposition}\label{multiple}
	Let $G = \langle t_j, K \mid t_j A_j t_j^{-1} = \varphi_j(A_j) \rangle$, $j=1,\dots,n$ be a multiple HNN-extension, where $K$ is a finite abelian $p$-group. For a subgroup $L\leq K$, let
	\[
	\mathcal D(L)=\bigl\langle \varphi_j(\alpha)\alpha^{-1} \mid 1\leq j\leq n,\ \alpha \in A_j \cap L\bigr\rangle.
	\]
	The operator $\mathcal D$ is monotone: if $L\leq L'$, then $\mathcal D(L)\leq\mathcal D(L')$. We define a descending series of subgroups in $K$ by $D_0 = K$ and $D_i = \mathcal D(D_{i-1})$ for $i\geq 1$.
	Then $G$ is a residually finite $p$-group if and only if there exists $m \in \mathbb{N}$ such that $D_m = \{ 1 \}$.
\end{proposition}
\begin{proof}
	Assume first, that there exists $m \in \mathbb{N}$ such that $D_m = \{ 1 \}$. We will prove that $G$ is a residually finite $p$-group using Theorem \ref{Wilkes}. Notice that in this case we have a single vertex group,  the group $K$,  and $n$ edge groups, which we will denote by   $E_j, j \in \{1,\dots,n\}$. Then, if $\varphi_j(A_j) = B_j$ for every $j$, we have the edge monomorphisms:
	\[ f_{\alpha(e_j)} : E_j \to K \quad \text{and} \quad f_{\omega(e_j)} : E_j \to K \]
	with $f_{\alpha(e_j)}(E_j) = A_j$ and $f_{\omega(e_j)}(E_j) = B_j$. 

	Consider now our first subgroup in the series, $D_1$. We have that $D_1$ is a proper subgroup of $K$ since in different case $D_i$ would be equal to $K$ for every $i$ and we have assumed that there exists $m \geq 0$ such that $D_m = \{ 1 \}$. Since $K$ is a finite abelian $p$-group we can find a subgroup $K_1$ of $K$ of index $p$ such that $D_1 \subseteq K_1$. We choose $K^{(1)}$ (the first step of the chief series for $K$) to be $K_1$. Then for each $j \in \{1,\dots,n\}$ we have:
	\[ \varphi_j(A_j \cap K_1) = B_j \cap K_1 \quad (1) \]
	Indeed, if $a \in A_j \cap K_1$, since $\varphi_j(a) = a \cdot \varphi_j(a)a^{-1}$ and $\varphi_j(a)a^{-1}$ also belongs to $K_1$ we get that $\varphi_j(a) \in K_1$. 
	Thus $\varphi_j(a) \in B_j \cap K_1$ and hence $\varphi_j(A_j \cap K_1) \subseteq B_j \cap K_1$. 
	On the other hand, if $b \in B_j \cap K_1$ then $b = \varphi_j(a)$ for some $a \in A_j$. But $\varphi_j(a)a^{-1} \in K_1 \Rightarrow b a^{-1} \in K_1 \Rightarrow a \in K_1$. 
	Thus $a \in A_j \cap K_1$ and hence $B_j \cap K_1 \subseteq \varphi_j(A_j \cap K_1)$ and the equality (1) holds.

	Notice that (1) is equivalent to Condition (I) of Theorem \ref{Wilkes} for the first step. Indeed, since  $\varphi_j = f_{\omega(e_j)} \circ f_{\alpha(e_j)}^{-1}$ for every $j \in \{1,\dots,n\}$, if we choose ${E_{j}}^{(1)}$ to be $f_{\alpha(e_j)}^{-1}(A_j \cap K_1)$ then (1) gives us 
	\[ f_{\alpha(e_j)}({E_{j}}^{(1)}) = A_j \cap K_1 \quad \text{and} \quad f_{\omega(e_j)}({E_{j}}^{(1)}) = B_j \cap K_1. \]

	Now regarding the second condition of the theorem, for $k=0$ we have $\gamma^{(0)}(G_v) = K/K_1$ and $\varphi_j(\alpha) \equiv \alpha \pmod{K_1}$ for all $j \in \{1,\dots,n\}$ since $D_1 \subseteq K_1$ and thus we have:
	\[ f_{\alpha(e_j)}(g) \equiv f_{\omega(e_j)}(g) \pmod{K_1}, \text{ for every } g \in E_j. \]
	Therefore both conditions of the theorem hold for the first step.

	Let us now define the corresponding series for $K_1$ by $D_0' = K_1$ and $D_i' = \mathcal D(D_{i-1}')$. Since $D_0'=K_1\subseteq K=D_0$, monotonicity of $\mathcal D$ gives inductively $D_i' \subseteq D_i$ for every $i$. \\
	Since there exists $m \geq 0$ such that $D_m = \{ 1 \}$ then $D_m' = \{ 1 \}$. So now we have the same situation for $K_1$ that we had for the original vertex group $K$. So we can follow the same procedure to construct $K_2$ which will be the second step for the chief series of $K$. Since $K$ is a finite group, we can continue the same way until we reach the trivial group.

	In order to prove the converse, assume that the series $(D_i)$ does not terminate at the trivial subgroup. Since $D_1\leq D_0$ and $\mathcal D$ is monotone, the series is descending, and since $K$ is finite, there exists $1\neq x\in K$ such that $x\in D_i$ for every $i\in\mathbb{N}$. We claim that $D_i\leq\gamma_{i+1}(G)$ for every $i\geq 0$. Indeed, $D_0=K\leq\gamma_1(G)$. If $D_{i-1}\leq\gamma_i(G)$, then every generator of $D_i$ has the form $\varphi_j(\alpha)\alpha^{-1}=[t_j,\alpha]$ with $\alpha\in A_j\cap D_{i-1}$, and therefore lies in $[G,\gamma_i(G)]=\gamma_{i+1}(G)$. Hence $x\in\gamma_\omega(G)$, and thus $G$ is not residually nilpotent and consequently not a residually finite $p$-group.
\end{proof}

In the following lemma we show that, in the case of a single HNN-extension, the condition given in the above proposition is equivalent to the condition given in Theorem~\ref{primecore}.
\begin{lemma}
	Let $G = \langle t, K \mid t A t^{-1} = \varphi(A) \rangle$ be an HNN-extension where $K$ is a finite abelian $p$-group, and let $D_i$ be the descending series of Proposition~\ref{multiple} (with $n=1$), so that $D_0 = K$ and $D_i = \langle \varphi(\alpha)\alpha^{-1} \mid \alpha \in A \cap D_{i-1} \rangle$.
	Then there exists $m \in \mathbb{N}$ such that $D_m = \{ 1 \}$ if and only if the order of $\varphi$ restricted to the core $H$ is a power of $p$.
\end{lemma}
\begin{proof}
	Assume first that the order of $\varphi|_H$ is a power of $p$. We will prove that the series terminates in the trivial group after finite steps. Assume on the contrary that the sequence stabilizes at a nontrivial subgroup $D_l$, so that $D_l = \langle \varphi(\alpha)\alpha^{-1} \mid \alpha \in A \cap D_l \rangle$.

	Let $h$ be the map $h: A \cap D_l \to K$ such that $h(\alpha) = \varphi(\alpha)\alpha^{-1}$.
	Notice that, since $K$ is abelian, the map $h$ is a group homomorphism and $\text{Im} h = D_l$. Since $|\text{Im} h| \leq |A \cap D_l|$ we have, $|D_l| \leq |A \cap D_l|$. But $A \cap D_l \subseteq D_l$ and thus $D_l = A \cap D_l$ which means that $D_l \subseteq A$. Hence $D_l = \langle \varphi(\alpha)\alpha^{-1} \mid \alpha \in D_l \rangle$.

	Since $\alpha \in D_l$ and $\varphi(\alpha)\alpha^{-1} \in D_l$ we have that $\varphi(\alpha) \in D_l$.
	Therefore $\varphi(D_l) \subseteq D_l$, and since $\varphi$ is injective and $D_l$ is finite, $\varphi(D_l) = D_l$ and therefore $D_l$ is a subset of the core $H$. Now since $\varphi|_{D_l}$ has an order that is a power of $p$ we have that $\varphi$ acts as a $p$-group automorphism onto a finite abelian $p$-group. Then by Fixed-Point Theorem we have that there exists $z \neq 1$ such that $\varphi(z) = z$. Therefore the kernel $\text{Ker} h$ is not trivial. But since $|\text{Ker} h| \cdot |\text{Im} h| = |D_l|$ we deduce that $|\text{Im} h| < |D_l|$ which is a contradiction since $\text{Im} h = D_l$.

	In order to prove the inverse we define the series of subgroups in the core $H$ by $H_0 = H$ and $H_i = \langle \varphi(x)x^{-1} \mid x \in H_{i-1} \rangle$.
	We assume that there exists $m \geq 0$ such that $D_m = \{ 1 \}$. Notice that since $H_0 \subseteq D_0 = K$ and $H_0 \subseteq A$ we have that $H_1 \subseteq D_1$ and similarly we get $H_i \subseteq D_i$ for every $i$. Therefore $H_m = \{ 1 \}$. 

	Assume now that the order of $\varphi|_H$ is not a power of $p$ and therefore there exists some prime $q \neq p$ such that $q \mid \operatorname{ord}(\varphi|_H)$, that is $\operatorname{ord}(\varphi|_H) = \mu \cdot q$, for some $\mu \in \mathbb{N}$. We define the map $\psi = \varphi^\mu$. Then $\operatorname{ord}(\psi|_H) = q$.
	Since $\psi = \varphi^\mu$ we have that $\psi(H_i) \subseteq H_i$ for every $i \in \{0, \dots, m\}$.
	Also, since $\operatorname{ord}(\psi|_H) = q$ we can deduce that there exists $k \in \{0, \dots, m-1\}$ such that for some $H_k$, there exists $x \in H_k$ with $\psi(x) \neq x$, while for every $y \in H_{k+1}$ we have $\psi(y) = y$. 

	Let $d = \psi(x)x^{-1}$. Then $d \in H_{k+1}$, since $\varphi(H_k)=H_k$ and
	\[\psi(x)x^{-1}=\prod_{i=0}^{\mu-1}\varphi(\varphi^{i}(x))\varphi^{i}(x)^{-1}\]
	with $\varphi^{i}(x)\in H_k$. Since $\psi(x)=xd$ we have:
	\[ \psi^2(x) = \psi(x \cdot d) = \psi(x) \cdot \psi(d) = \psi(x) \cdot d = x d \cdot d = x d^2 \]
	Inductively we get $\psi^q(x) = x d^q$. But $\operatorname{ord}(\psi|_H) = q$, thus $\psi^q(x) = x \Rightarrow x d^q = x \Rightarrow d^q = 1$. But since $H$ is a $p$-group that implies $d = 1$ and thus $\psi(x) = x$, which is a contradiction.
\end{proof}
\subsection{General graphs of groups}
Consider  now  a graph of groups where the vertex groups are finite abelian $p$-groups. We will first prove that if the underlying graph of the graph of groups is a tree then its fundamental group is always a residually finite $p$-group.
\begin{proposition}
	Let $(\mathcal G,T)$ be a finite tree of groups whose vertex groups are finite abelian $p$-groups, for a fixed prime $p$. Then $\pi_1(\mathcal G,T)$ is a residually finite $p$-group.
\end{proposition}

\begin{proof}
	Since $T$ is a tree, by Remark~\ref{rem:Wilkes-tree},  it suffices to construct chief series satisfying condition~(I) of Theorem~\ref{Wilkes}.  Choose a root vertex of $T$. We construct compatible chief series by successively attaching vertices, each joined by a single edge to the subtree already constructed.

	For the subtree consisting only of the root, choose any chief series of its vertex group. Suppose now that we have constructed compatible chief series  for all vertex and edge groups of a connected subtree $S$, indexed as
	\[
	G_x=G_x^{(0)}\geq G_x^{(1)}
	\geq\cdots\geq G_x^{(L)}=1, 
	 \]
	  for each $x\in V(S)\cup E(S).$
	Attach now  a new vertex $v$ to a vertex $u$ of $S$ by an edge $e$, oriented from $u$ to $v$. Write $A=f_{\alpha(e)}(G_e)\leq G_u$, $B=G_v$ and $C=f_{\omega(e)}(G_e)\leq B$.   We consider for  the new edge group   the series
	 \[
	E^{(i)}
	=
	f_{\alpha(e)}^{-1}
	\bigl(A\cap G_u^{(i)}\bigr),  0\leq i\leq L.
	\]
	Each factor $E^{(i)}/E^{(i+1)}$ embeds into $G_u^{(i)}/G_u^{(i+1)}$, so it has order either $1$ or $p$.   Transport this chief  series into $C$ by setting $C^{(i)}=f_{\omega(e)}(E^{(i)})$. Thus   we have the chief series \[C=C^{(0)}\geq C^{(1)}\geq\cdots\geq C^{(L)}=1.\]  Since $B$ is abelian, every $C^{(i)}$ is normal in $B$.

	The quotient $B/C$ is a finite abelian $p$-group. Choose a chief series of $B/C$ and lift it to a series $B=B^{(0)}\geq B^{(1)}\geq\cdots\geq B^{(m)}=C$ whose successive factors have order $p$. If $B=C$, take $m=0$.

	We now extend the indexing to $0,\ldots,L+m$. For every previously constructed vertex or edge group, let $\widehat G_x^{(i)}=G_x^{(\max\{0,i-m\})}$   and for  the new edge group, let $\widehat G_e^{(i)}=E^{(\max\{0,i-m\})}$.  These are chief series with repeated terms allowed.  Now, for the new vertex group, we define
	\[
	\widehat G_v^{(i)}
	=
	\begin{cases}
		B^{(i)}, & 0\leq i\leq m,\\[1mm]
		C^{(i-m)}, & m<i\leq L+m.
	\end{cases}
	\]
	 In particular, all terms of the new vertex series are normal in $B$, because $B$ is abelian.   We can see that compatibility  on every edge of $S$ is preserved   as  all its vertex and edge series have been delayed by the same number $m$ of repeated initial terms.

	At the new edge, compatibility at $u$, namely $f_{\alpha(e)}(\widehat G_e^{(i)})=A\cap\widehat G_u^{(i)}$, follows directly from the definition of $E^{(i)}$. For compatibility at $v$, first suppose $0\leq i\leq m$. Then $\widehat G_e^{(i)}=G_e$ and $\widehat G_v^{(i)}=B^{(i)}\geq C$, so $f_{\omega(e)}(\widehat G_e^{(i)})=C=C\cap\widehat G_v^{(i)}$. If $m<i\leq L+m$, then $f_{\omega(e)}(\widehat G_e^{(i)})=C^{(i-m)}=C\cap\widehat G_v^{(i)}$. Thus condition~(I) holds on the enlarged subtree.

	Since $T$ is finite, repeating this construction produces compatible chief series for every vertex and edge group.  Condition~(I) of Theorem~\ref{Wilkes} is therefore satisfied. As $T$ is a tree, condition~(II) follows by Remark~\ref{rem:Wilkes-tree}, and  so  $\pi_1(\mathcal G,T)$ is a residually finite $p$-group.
\end{proof}
We now record two properties of abelian pushouts that will be used in the rest of this section.
\begin{lemma}\label{lem:abelian-pushout}
	Let $U$ and $V$ be abelian groups, and let $\sigma:C\to U$ and $\tau:C\to V$ be embeddings of a group $C$. Let
	\[
	U\times_C V
	=
	(U\times V)/
	\{(\sigma(c),\tau(c)^{-1}):c\in C\}
	\]
	be the abelian pushout, and let $\iota_U:U\to U\times_C V$ and $\iota_V:V\to U\times_C V$ be the natural maps.
	\begin{itemize}
		\item[(a)] The maps $\iota_U$ and $\iota_V$ are injective, and $\iota_U(U)\cap\iota_V(V)=\iota_U(\sigma(C))=\iota_V(\tau(C))$.
		\item[(b)] Suppose that $U'\leq U$ and $V'\leq V$ satisfy $\sigma^{-1}(U')=\tau^{-1}(V')=C'$. Then the natural map $U'\times_{C'}V'\longrightarrow U\times_C V$ is injective  and its image intersects $\iota_U(U)$ and $\iota_V(V)$ in precisely $\iota_U(U')$ and $\iota_V(V')$, respectively.
	\end{itemize}
\end{lemma}
\begin{proof}
	(a) If $\iota_U(u)=\iota_V(v)$ for some $u\in U$ and $v\in V$, then $(u,v^{-1})=(\sigma(c),\tau(c)^{-1})$ for some $c\in C$, that is, $u=\sigma(c)$ and $v=\tau(c)$. Taking $v=1$, injectivity of $\tau$ gives $c=1$ and hence $u=1$, so $\iota_U$ is injective; similarly, $\iota_V$ is injective. The same computation shows that $\iota_U(U)\cap\iota_V(V)\leq\iota_U(\sigma(C))$, and the defining relations give $\iota_U(\sigma(c))=\iota_V(\tau(c))$ for every $c\in C$.

	(b) The relation subgroup defining $U\times_C V$ intersects $U'\times V'$ in $\{(\sigma(c),\tau(c)^{-1}):c\in C'\}$, since $\sigma(c)\in U'$ implies $c\in C'$. This proves injectivity. If the image of $u\in U$ equals the image of $(u',v')\in U'\times V'$, then $(uu'^{-1},v'^{-1})=(\sigma(c),\tau(c)^{-1})$ for some $c\in C$. Since $\tau(c)=v'\in V'$, we have $c\in C'$, and therefore $u\in U'$. The assertion for $V$   holds as well.
\end{proof}

 Let $(\mathcal G,\Gamma)$ be a finite connected graph of groups whose vertex groups are finite abelian $p$-groups, for a fixed prime $p$. Choose a spanning tree $T$ of $\Gamma$ and an orientation $E^+(\Gamma)$ and let $G=\pi_{1}(\mathcal{G},\Gamma,T)$. We form the abelian pushout along $T$
\[
P=
	\left(\prod_{v\in V(\Gamma)}G_v\right)
	\Big/
	\left\langle
	f_{\alpha(e)}(c)
	\,
	\cdot f_{\omega(e)}(c)^{-1}:
	e\in E^+(T),\ c\in G_e
	\right\rangle,
\]
where each $G_v$ is identified with its copy in the direct product and $E^+(T)=E^+(\Gamma)\cap E(T)$. Let $\iota_v:G_v\to P$ be the natural maps and $E_0=E^+(\Gamma)\setminus E^+(T)$. Applying Lemma~\ref{lem:abelian-pushout}(a) successively along $T$ shows that the maps $\iota_v$ are injective, so we regard them as embeddings. Moreover, $P$ is a finite abelian $p$-group.

For each $e\in E_{0}$, set $A_e=\iota_{\alpha(e)}(f_{\alpha(e)}(G_e))$ and $B_e=\iota_{\omega(e)}(f_{\omega(e)}(G_e))$, and define the isomorphism $\varphi_e:A_e\longrightarrow B_e$ by
\[
\varphi_e\bigl(\iota_{\alpha(e)}
	(f_{\alpha(e)}(c))\bigr)
	=
	\iota_{\omega(e)}(f_{\omega(e)}(c)),
	 c\in G_e.
\]
We consider the multiple HNN extension
\[
\Lambda=
	\left\langle
	P,\ t_e, \:e\in E_{0}
	\ \middle|\
	t_eat_e^{-1}=\varphi_e(a), a\in A_e
	\right\rangle.
\]
Let also $\mathcal D$ be the operator of Proposition~\mbox{\ref{multiple}} for $\Lambda$, so that $\mathcal D(L)=\langle\varphi_e(a)a^{-1}: e\in E_0,\ a\in A_e\cap L\rangle$ for $L\leq P$. We define a descending sequence of subgroups of $P$ by $D_0=P$ and $D_{n+1}=\mathcal D(D_n)$ for $n\geq 0$, and let $D_\infty=\bigcap_{n\geq 0}D_n$. Since $P$ is finite, $D_\infty$ is the subgroup at which this sequence stabilizes.
 
The group $\Lambda$ constructed   above 
 is the partial abelianization along $T$ introduced by
Aschenbrenner and Friedl in \cite[Sections~3.2.1--3.2.2]{AF2013}.
The implication from residual $p$-finiteness of $\Lambda$
to residual $p$-finiteness of the original fundamental group
is a special case of \cite[Lemma~3.22]{AF2013}.
We now prove the converse implication.

\begin{proposition}\label{prop:general-graph-residually-p}
 
	 Let $(\mathcal G,\Gamma)$ be a finite connected graph of groups whose vertex groups are finite abelian $p$-groups, for a fixed prime $p$, with the notation above. If $\pi_1(\mathcal G,\Gamma)$ is a residually finite $p$-group, then $\Lambda$ is a residually finite $p$-group.
\end{proposition}

\begin{proof}
	  Suppose  that $G$ is a residually finite $p$-group. By Lemma~\ref{lem:vertex-injective}, there is a homomorphism $f:G\longrightarrow Q$ to a finite $p$-group that is injective on every vertex group. Choose a chief series $Q=Q_0\geq Q_1\geq\cdots\geq Q_M=1$. The factors of a chief series of a finite $p$-group are central, so $[Q,Q_k]\leq Q_{k+1}$ for $0\leq k<M$.

	For each vertex $v$ and edge $e$, define $G_{v,k}=\{g\in G_v:f(g)\in Q_k\}$ and $G_{e,k}=\{c\in G_e:f(f_{\alpha(e)}(c))\in Q_k\}$. The edge relations and normality of $Q_k$ imply
	\begin{equation}\label{eq:pushout-compatible}
		\begin{aligned}
			f_{\alpha(e)}(G_{e,k})
			&=
			f_{\alpha(e)}(G_e)\cap G_{\alpha(e),k},\\
			f_{\omega(e)}(G_{e,k})
			&=
			f_{\omega(e)}(G_e)\cap G_{\omega(e),k}.
		\end{aligned}
	\end{equation}
	Here the stable letter associated to a tree edge is interpreted as $1$.

	For $0\leq k\leq M$, let $P_k=\prod_{v\in V(\Gamma)}\iota_v(G_{v,k})\leq P$. Lemma~\ref{lem:abelian-pushout}(b), applied successively along $T$ using \eqref{eq:pushout-compatible}, shows that $P_k$ is naturally the abelian pushout of the groups $G_{v,k}$ along the tree-edge groups $G_{e,k}$. The same induction gives
	\begin{equation}\label{eq:pushout-strict}
		P_k\cap\iota_v(G_v)=\iota_v(G_{v,k})  ,  v\in V(\Gamma) .
	\end{equation}
	Indeed, when a new vertex is attached, the intersection of the already constructed subgroup pushout with the attaching edge image is precisely the image of $G_{e,k}$, by the induction hypothesis at the old endpoint. The same holds at the new endpoint by \eqref{eq:pushout-compatible}. Lemma~\ref{lem:abelian-pushout}(b) therefore preserves both the embedding and the required intersections.

	Since $f$ is injective on every vertex group,  we have  $P_0=P$ and $P_M=1$. For each $k<M$, the homomorphisms $G_{v,k}\longrightarrow Q_k/Q_{k+1}$, $g\longmapsto f(g)Q_{k+1}$, agree on the tree-edge identifications. Since the   pushout  is abelian, they induce a homomorphism $\theta_k:P_k\longrightarrow Q_k/Q_{k+1}$. Set $R_k=\ker\theta_k$. Then
	\begin{equation}\label{eq:pushout-kernel}
		P_{k+1}\leq R_k\leq P_k   \: \text{ and } \:
		 R_k\cap\iota_v(G_v)=\iota_v(G_{v,k+1}).
	\end{equation}
	The first assertion follows from the definition of $P_{k+1}$. For the second, use \eqref{eq:pushout-strict} and the definition of $\theta_k$ on each $\iota_v(G_{v,k})$.  By \eqref{eq:pushout-compatible} and \eqref{eq:pushout-strict}, $\varphi_e(A_e\cap P_k)=B_e\cap P_k$, and hence
	\begin{equation}\label{eq:pushout-preserve}
		\mathcal D(P_k)\leq P_k  ,  0\leq k\leq M .
	\end{equation}

	Let $k<M$ and $a\in A_e\cap P_k$. We may write $a=\iota_{\alpha(e)}(f_{\alpha(e)}(c))$ with $c\in G_{e,k}$. The defining relation in $G$ gives $f(f_{\omega(e)}(c))=f(t_e)\,f(f_{\alpha(e)}(c))\,f(t_e)^{-1}$. Since $[Q,Q_k]\leq Q_{k+1}$, these two elements have the same image in $Q_k/Q_{k+1}$. Therefore $\theta_k(\varphi_e(a)a^{-1})=1$, and consequently
	\begin{equation}\label{eq:pushout-D-kernel}
		\mathcal D(P_k)\leq R_k.
	\end{equation}

	On the other hand, $A_e$ lies in a vertex group image, so \eqref{eq:pushout-strict} and \eqref{eq:pushout-kernel} imply $A_e\cap R_k=A_e\cap P_{k+1}$. Thus, by \eqref{eq:pushout-preserve}, $\mathcal D(R_k)=\mathcal D(P_{k+1})\leq P_{k+1}$. Together with monotonicity and \eqref{eq:pushout-D-kernel}, this gives $\mathcal D^2(P_k)\leq P_{k+1}$. Inductively,  we have  $D_{2k}\leq P_k$ for $0\leq k\leq M$, so $D_{2M}=1$.

	Since $P$ is a finite abelian $p$-group, Proposition~\ref{multiple} now implies that $\Lambda$ is a residually finite $p$-group.
\end{proof}
Combining Proposition~\ref{prop:general-graph-residually-p} with \cite[Lemma~3.22]{AF2013}, we obtain the following.
\begin{corollary}\label{cor:general-graph-residually-p}
	Let $(\mathcal G,\Gamma)$ be a finite connected graph of groups whose vertex groups are finite abelian $p$-groups, for a fixed prime $p$, with the notation above. Then $\pi_1(\mathcal G,\Gamma)$ is a residually finite $p$-group if and only if $\Lambda$ is a residually finite $p$-group.
\end{corollary}

\begin{remark}
Since $P$ is a finite abelian $p$-group, Corollary~\ref{cor:general-graph-residually-p} and Proposition~\ref{multiple} show that $\pi_1(\mathcal G,\Gamma)$ is a residually finite $p$-group if and only if $D_m$ is trivial for some $m\geq 0$, where $(D_n)_{n\geq 0}$ is the sequence defined above.
\end{remark}	
	 \begin{theorem}\label{thm:graph-p-residual}
	Let $(\mathcal G,\Gamma)$ be a finite connected graph of groups whose vertex groups are finite abelian $p$-groups, for a fixed prime $p$,   with the notation above.  For each vertex $v$, let $N_v=\iota_v^{-1}(D_\infty)$ and $N=\bigcup_{v\in V(\Gamma)}N_v$, where each $N_v$ is  a subgroup of $G$. Then
	\[
	(N_p)_\omega(\Lambda)=(D_\infty)^\Lambda
	\qquad\text{and}\qquad
	(N_p)_\omega(G)=N^G.
	\]
	Moreover, $(N_p)_\omega(G)\cap G_v=N_v$ for every $v\in V(\Gamma)$.
\end{theorem}

\begin{proof}
	Since $\mathcal D$ is monotone and $D_1\leq D_0$, induction gives $D_{n+1}\leq D_n$ for every $n$. Finiteness of $P$ therefore implies that the sequence stabilizes, and
	\begin{equation}\label{eq:stable-D-infinity}
		D_\infty
		=
		\left\langle
		\varphi_e(a)a^{-1}:
		e\in E_0,\ a\in A_e\cap D_\infty
		\right\rangle.
	\end{equation}

	We first prove that $D_\infty$ is compatible with every attaching isomorphism:
	\begin{equation}\label{eq:D-infinity-compatible}
		\varphi_e(A_e\cap D_\infty)
		=
		B_e\cap D_\infty
		\qquad(e\in E_0).
	\end{equation}
	If $a\in A_e\cap D_\infty$, then $\varphi_e(a)a^{-1}\in D_\infty$ by \eqref{eq:stable-D-infinity}, and hence $\varphi_e(a)\in B_e\cap D_\infty$. This proves one inclusion. Conversely, suppose that $b=\varphi_e(a)\in B_e\cap D_\infty$, where $a\in A_e$. We prove inductively that $a\in D_n$ for every $n$. This holds for $n=0$. If $a\in D_n$, then $ba^{-1}=\varphi_e(a)a^{-1}\in D_{n+1}$. Since $b\in D_\infty\leq D_{n+1}$, it follows that $a\in D_{n+1}$. Thus $a\in D_\infty$, proving \eqref{eq:D-infinity-compatible}.

	 We now calculate $(N_p)_\omega(\Lambda)$. The defining relations of $\Lambda$ give $\varphi_e(a)a^{-1}=[t_e,a]$ for $a\in A_e$. Consequently, induction gives $D_n\leq\gamma_{n+1}(\Lambda)$ for $n\geq 0$. Therefore $D_\infty\leq\gamma_\omega(\Lambda)\leq(N_p)_\omega(\Lambda)$, and normality of the latter subgroup implies
	\begin{equation}\label{eq:Lambda-residual-inclusion}
		(D_\infty)^\Lambda
		\leq(N_p)_\omega(\Lambda).
	\end{equation}

	By \eqref{eq:D-infinity-compatible}, each $\varphi_e$ induces an isomorphism $\overline\varphi_e:A_eD_\infty/D_\infty\longrightarrow B_eD_\infty/D_\infty$. The quotient $\overline\Lambda=\Lambda/(D_\infty)^\Lambda$ has the presentation
	\[
	\overline\Lambda
	=
	\left\langle
	P/D_\infty,\ t_e  ,  e\in E_0
	 \ \middle|\
	t_e\overline a\,t_e^{-1}
	=
	\overline\varphi_e(\overline a),  \:
	 \overline a\in A_eD_\infty/D_\infty
	\right\rangle.
	\]
	In particular, it is a multiple HNN extension with base group $P/D_\infty$.

	The sequence from Proposition~\ref{multiple} for this quotient HNN extension is $\overline D_n=D_n/D_\infty$. Indeed, this follows inductively from $D_\infty\leq D_n$ and
	\[
	(A_eD_\infty/D_\infty)\cap(D_n/D_\infty)
	=
	(A_e\cap D_n)D_\infty/D_\infty.
	\]
	Since $D_n=D_\infty$ for all sufficiently large $n$, this quotient sequence terminates at the trivial subgroup. Proposition~\ref{multiple} therefore shows that $\overline\Lambda$ is a residually finite $p$-group. Together with \eqref{eq:Lambda-residual-inclusion}, this proves
	\begin{equation}\label{eq:Lambda-residual-formula}
		(N_p)_\omega(\Lambda)=(D_\infty)^\Lambda.
	\end{equation}

	We next observe that
	\begin{equation}\label{eq:D-infinity-vertex-generation}
		D_\infty
		=
		\left\langle
		\iota_v(N_v):v\in V(\Gamma)
		\right\rangle.
	\end{equation}
	The right-hand side is contained in $D_\infty$ by definition. For the reverse inclusion, consider a generator $\varphi_e(a)a^{-1}$ in \eqref{eq:stable-D-infinity}. The element $a$ lies in $A_e\cap D_\infty\leq\iota_{\alpha(e)}(G_{\alpha(e)})\cap D_\infty=\iota_{\alpha(e)}(N_{\alpha(e)})$. By \eqref{eq:D-infinity-compatible}, $\varphi_e(a)$ lies in $\iota_{\omega(e)}(N_{\omega(e)})$. Thus every generator in \eqref{eq:stable-D-infinity} belongs to the right-hand side of \eqref{eq:D-infinity-vertex-generation}.

	 We prove that $N^G\leq(N_p)_\omega(G)$. Let $f:G\to Q$ be an arbitrary homomorphism to a finite $p$-group, and let $K_v=\ker(f|_{G_v})=G_v\cap\ker f$. By Lemma~\ref{lem:quotient-graph}, these subgroups define a quotient graph of groups $(\mathcal G_f,\Gamma)$ with vertex groups $G_v/K_v$ and edge groups $G_e/K_e$. Let $G_f=\pi_1(\mathcal G_f,\Gamma,T)$. The homomorphism $f$ induces a homomorphism $f_f:G_f\longrightarrow Q$ that is injective on every vertex group. By Lemma~\ref{lem:vertex-injective}, the group $G_f$ is a residually finite $p$-group.

	Let $P_f$ be the abelian pushout of the quotient vertex groups along $T$, and let $\Lambda_f$ be the associated multiple HNN extension. By Proposition~\ref{prop:general-graph-residually-p}, $\Lambda_f$ is a residually finite $p$-group.

	The quotient maps $G_v\to G_v/K_v$ induce a homomorphism $\pi_f:P\longrightarrow P_f$. Together with $t_e\mapsto t_e$, it induces a homomorphism $\widehat\pi_f:\Lambda\longrightarrow\Lambda_f$. Because $\Lambda_f$ is a residually finite $p$-group, every element of $(N_p)_\omega(\Lambda)$ lies in $\ker\widehat\pi_f$. By \eqref{eq:Lambda-residual-formula}, this gives $\pi_f(D_\infty)=1$, where we use the embedding of $P_f$ in $\Lambda_f$.

	For each vertex $v$, let $\iota_{v,f}:G_v/K_v\to P_f$ be the natural embedding. If $x\in N_v$, then $\iota_{v,f}(xK_v)=\pi_f(\iota_v(x))=1$. Injectivity of $\iota_{v,f}$ implies that $x\in K_v$, and hence $f(x)=1$. Thus every homomorphism from $G$ to a finite $p$-group kills every $N_v$. Consequently,
	\begin{equation}\label{eq:G-residual-first-inclusion}
		N^G\leq(N_p)_\omega(G).
	\end{equation}

	 Finally, we prove that $G/N^G$ is a residually finite $p$-group. For a tree edge $e$, the equality $\iota_{\alpha(e)}(f_{\alpha(e)}(c))=\iota_{\omega(e)}(f_{\omega(e)}(c))$ for $c\in G_e$ shows that $f_{\alpha(e)}^{-1}(N_{\alpha(e)})=f_{\omega(e)}^{-1}(N_{\omega(e)})$. For an edge outside $T$, the same conclusion follows from \eqref{eq:D-infinity-compatible}.   We denote  the common subgroup by $N_e$.

	By Lemma~\ref{lem:quotient-graph}, we therefore obtain a quotient graph of groups $(\overline{\mathcal G},\Gamma)$ with vertex groups $G_v/N_v$ and edge groups $G_e/N_e$, together with an isomorphism $G/N^G\cong\pi_1(\overline{\mathcal G},\Gamma,T)$, and moreover $G_v\cap N^G=N_v$ for every vertex $v$. The abelian pushout of the vertex groups of $(\overline{\mathcal G},\Gamma)$ along $T$ is naturally
	\[
	P/
	\left\langle
	\iota_v(N_v):v\in V(\Gamma)
	\right\rangle
	=
	P/D_\infty,
	\]
	by \eqref{eq:D-infinity-vertex-generation}. The corresponding multiple HNN extension is $\overline\Lambda=\Lambda/(D_\infty)^\Lambda$, which was shown above to be a residually finite $p$-group. Corollary~\ref{cor:general-graph-residually-p} now implies that $G/N^G$ is a residually finite $p$-group. Hence $(N_p)_\omega(G)\leq N^G$. Together with \eqref{eq:G-residual-first-inclusion}, this proves $(N_p)_\omega(G)=N^G$, and consequently $(N_p)_\omega(G)\cap G_v=N^G\cap G_v=N_v$.
\end{proof}
	\section{Graphs of finite abelian groups}\label{sec:finite-abelian}
		\subsection{Single and multiple HNN-extensions}
 In this subsection we consider single and multiple HNN-extensions whose base group is an arbitrary finite abelian group. We first consider the case of a single HNN-extension. In this setting, residual nilpotency is no longer equivalent to being a residually finite $p$-group for a single prime $p$ since the primary components interact through commutators of elements of coprime orders, and each component contributes its own $p$-residual. 

 We recall the criterion of Raptis and Varsos for a single HNN-extension with finite base group and compute $\gamma_\omega(G)$ in the finite abelian case (Theorem~\ref{trivialcore}). We then extend this computation to multiple HNN-extensions (Theorem~\ref{thm:multiple-abelian-nilpotent-residual}) and deduce a criterion for residual nilpotency (Corollary~\ref{thm:multiple-abelian-residually-nilpotent}).

\begin{theorem}[Raptis--Varsos, {\cite[Theorem~4]{RV}}]
	Let $K$ be a finite group, let $A,B\leq K$ be isomorphic
	subgroups via an isomorphism $\varphi:A\to B$, and let
	\[
	G=\langle t,K\mid tat^{-1}=\varphi(a),\ a\in A\rangle.
	\]
	Then $G$ is residually nilpotent if and only if $K$ is
	nilpotent, the subgroups $A$ and $B$ have index in $K$
	a power of a prime $p$, and each HNN-extension
	\[
	G_i=\langle t,K_i\mid tat^{-1}=\varphi(a),\ a\in A_i\rangle
	\]
	is a residually finite $p_i$-group, where $K_i$ is the
	 $p_i$  -component  of $K$, $A_i=K_i\cap A$, and
	$B_i=K_i\cap B$.
\end{theorem}
\begin{remark}

When $K$ is finite abelian, the nilpotency condition in
the above theorem is automatic. Write
\[
K=K_1\times\cdots\times K_s,
\]
where each $K_i$ is a finite abelian $p_i$-group and the
primes $p_1,\dots,p_s$ are pairwise distinct. Put
$A_i=A\cap K_i$ and $B_i=B\cap K_i$. Since $\varphi$
preserves the primary components, we have
\[
A=\prod_{i=1}^{s}A_i,\qquad
B=\prod_{i=1}^{s}B_i,\qquad
\varphi(A_i)=B_i.
\]
Consequently,
\[
[K:A]=[K:B]=\prod_{i=1}^{s}[K_i:A_i].
\]
Thus the prime-power index condition is equivalent to
requiring that $A_i=B_i=K_i$ for all but at most one
index $i$.

Moreover, let $H$ be the core of the HNN-extension and
put $H_i=H\cap K_i$. Then $H_i$ is the core of the
corresponding HNN-extension $G_i$. By
Theorem~\ref{primecore}, the group $G_i$ is a residually
finite $p_i$-group if and only if
$\varphi|_{H_i}$ has  order a power of  $p_i$.

Therefore, in the finite abelian case, the
Raptis--Varsos criterion says that $G$ is residually
nilpotent if and only if at most one primary component
has a proper associated subgroup and
\[
\operatorname{ord}(\varphi|_{H_i})
\text{ is a power of }p_i  ,  i   \in \{1,..., s  \} .
\]
Equivalently, by Proposition~\ref{multiple}, the latter
condition can be expressed by requiring that each series
\[
D_{i,0}=K_i,\qquad
D_{i,n+1}
=
\left\langle
\varphi(a)a^{-1}:a\in A_i\cap D_{i,n}
\right\rangle
\]
eventually reaches the trivial subgroup.

 This formulation
will allow us to extend the criterion to multiple
HNN-extensions. In this setting, we will
show that residual nilpotency is equivalent to the
corresponding multiple HNN-extensions of the primary
components being residually finite $p_i$-groups, together with
the requirement that all associated subgroups have
indices that are powers of one common prime.
\end{remark}
We now extend Proposition~\ref{pgroup} to a single HNN-extension with an arbitrary finite abelian base group. Let
		$$K=K_{1}\times K_{2}\times\cdots\times K_{s}$$
		be a decomposition of the group $K$ in a direct product of finite abelian $p$-groups where each $K_{i}$ has order a power of a prime number $p_{i}$, $i\in\{1,\dots,s\}$. Then, since the orders of $K_{i}$, $K_{j}$ are coprime for $i\neq j$ we can write an HNN-extension of $K$ as follows.
		$$G=\langle K_{1}\times\cdots\times K_{s},t\hspace{1mm}|\hspace{1mm} tA_{1}t^{-1}=\varphi(A_{1}),\dots,tA_{s}t^{-1}=\varphi(A_{s})\rangle$$
		where each $A_{i}$ is a subgroup of $K_{i}$ for all $i\in\{1,\dots,s\}$.  Let also $H$ be the core of $G$, and write $\operatorname{ord}(\varphi|_{H\cap A_i})=p_i^{\lambda_i}\mu_i$, where $\lambda_i\geq 0$, $\mu_i\geq 1$ and $\gcd(p_i,\mu_i)=1$. We define the subsets
	\[
	\begin{aligned}
		\mathcal C
		&=
		\left\{
		[t^\nu k_i t^{-\nu},k_j]:
		\nu\in\mathbb Z,\;
		k_i\in K_i,\;
		k_j\in K_j,\;
		i\neq j
		\right\},\\
		\mathcal D
		&=
		\bigcup_{\substack{1\leq i\leq s\\\mu_i\neq 1}}
		\left\{
		[t^{p_i^{\lambda_i}},h]:
		h\in H\cap A_i
		\right\}.
	\end{aligned}
	\]

\begin{theorem}\label{trivialcore}
	Let $G$ be the HNN-extension described above, where $K=K_1\times\cdots\times K_s$ and $K_i$ is the  $p_i$  -component  of $K$.  Then $\gamma_\omega(G)=(\mathcal C\cup\mathcal D)^G$.
\end{theorem}

\begin{proof}
	Let $N=(\mathcal C\cup\mathcal D)^G$ and $\widetilde G=G/N$. For each $i$,  we  consider the HNN-extension
	\[
	P_i=
	\left\langle
	K_i,t
	\ \middle|\
	tat^{-1}=\varphi(a),\quad a\in A_i
	\right\rangle.
	\]
	Its core is $H\cap K_i=H\cap A_i$. Indeed, the core is the largest subgroup of the associated subgroup preserved by the attaching isomorphism, and $\varphi$ preserves the primary decomposition.

	Define a normal subgroup $R_i$ of $P_i$ by
	\[
	R_i=
	\begin{cases}
		1,&\mu_i=1,\\[1mm]
		\left\{[t^{p_i^{\lambda_i}},h]:
		h\in H\cap A_i\right\}^{P_i},&\mu_i\neq 1,
	\end{cases}
	\]
	and let $L_i=P_i/R_i$. If $\mu_i=1$, Theorem~\ref{primecore} shows that $L_i=P_i$ is a residually finite $p_i$-group. If $\mu_i\neq 1$, Proposition~\ref{pgroup} gives $R_i=\gamma_\omega(P_i)$, so $L_i$ is residually nilpotent. Thus every $L_i$ is residually nilpotent.

	We first prove that $N\leq\gamma_\omega(G)$. Every element of $\mathcal C$ belongs to $\gamma_\omega(G)$ by Corollary~\ref{coprime}. For each $i$, the natural homomorphism $P_i\to G$ sends $\gamma_\omega(P_i)$ into $\gamma_\omega(G)$. Consequently, Proposition~\ref{pgroup} shows that every element of $\mathcal D$ also belongs to $\gamma_\omega(G)$. Normality now gives $N\leq\gamma_\omega(G)$.

	It remains to prove that $\widetilde G$ is residually nilpotent. We use the same notation for the images of the generators in the quotient groups.

	 Let $1\neq g\in\widetilde G$. The relations imposed by $\mathcal C$ imply that conjugates of distinct primary factors commute, that is, $[t^a k_i t^{-a},t^b k_j t^{-b}]=1$ for $a,b\in\mathbb Z$ and $i\neq j$. Therefore we may write $g=t^m w_1\cdots w_s$, where each $w_i$ is a product of conjugates   $t^\nu k t^{-\nu}, k\in K_i$.

	If $m\neq 0$, the homomorphism   $\psi: \widetilde G\to \mathbb Z$ killing  every element of $K$   gives that $\psi(g) \neq 1$. Suppose therefore that $m=0$. Since $g\neq 1$, at least one  factor  $w_i$ is nontrivial.  For this $i$, we consider the homomorphism $\theta_i:\widetilde G\to L_i$ which fixes $t$, sends $K_i$ to its image in $L_i$ and kills $K_j$ for $j\neq i$. It is well defined, since it kills $\mathcal C$ and $\mathcal D$. Since $\theta_i$ maps the natural image of $L_i$ in $\widetilde G$, which contains $w_i$, isomorphically onto $L_i$, we have $\theta_i(g)=\theta_i(w_i)\neq 1$. Since $\mathbb{Z}$ and  $L_i$   are  residually nilpotent,   we know that there exists a map from $\tilde{G}$  to a nilpotent group   that  detects $g$.

	Consequently, $\widetilde G$ is residually nilpotent, so $\gamma_\omega(G)\leq N$. Together with the reverse inclusion proved above, this yields $\gamma_\omega(G)=N$.
\end{proof}
As a Corollary we get that in the case where the core $H$ of $G$ is trivial then $\gamma_{\om}(G)$ is the normal closure of the set $\big\{[t^{\nu}k_{i}t^{-\nu},k_{j}]\big\}$ in $G$ $(i\neq j)$.

We now turn to multiple HNN-extensions. Let $K$ be a finite abelian group, let
	$\varphi_j:A_j\to B_j$ be isomorphisms between subgroups
	of $K$, for $1\leq j\leq r$, and consider
\[
G=
	\left\langle
	K,t_1,\dots,t_r
	\ \middle|\
	t_jat_j^{-1}=\varphi_j(a),\quad
	a\in A_j,\quad 1\leq j\leq r
	\right\rangle.
\]
Write
\[
K=K_1\times\cdots\times K_s,
\]
where each $K_i$ is a finite abelian $p_i$-group and
	the primes $p_1,\dots,p_s$ are pairwise distinct.
	Put
\[
A_{j,i}=A_j\cap K_i,
	\qquad
	B_{j,i}=B_j\cap K_i.
\]
For each $i\in \{1,...,s\}$, we define
\[
D_{i,0}=K_i,\qquad
	D_{i,n+1}
	=
	\left\langle
	\varphi_j(a)a^{-1}:
	1\leq j\leq r,\quad
	a\in A_{j,i}\cap D_{i,n}
	\right\rangle, n\geq 0,
\]
and let
\[
D_{i,\infty}=\bigcap_{n\geq 0}D_{i,n}.
\]
Let $F=\langle t_1,\dots,t_r\rangle\leq G$, and define
\[
\mathcal C=
	\left\{
	[wxw^{-1},y]:
	w\in F,
	x\in K_i, y\in K_k,
	1\leq i,k\leq s, i\neq k
	\right\}.
\]
 
\begin{theorem}\label{thm:multiple-abelian-nilpotent-residual}
 
 Let $G$ be the multiple HNN-extension described above.  Then
	\[
	\gamma_\omega(G)
	=
	\left(
	\mathcal C\cup\bigcup_{i=1}^{s}D_{i,\infty}
	\right)^G.
	\]
\end{theorem}

\begin{proof}
	Since each $\varphi_j$ preserves the primary
	decomposition, we have
	\[
	A_j=\prod_{i=1}^{s}A_{j,i},
	\qquad
	B_j=\prod_{i=1}^{s}B_{j,i},
	\qquad
	\varphi_j(A_{j,i})=B_{j,i}.
	\]
	Put
	\[
	N=
	\left(
	\mathcal C\cup\bigcup_{i=1}^{s}D_{i,\infty}
	\right)^G.
	\]
	We first prove that $N\leq\gamma_\omega(G)$.

	If $w\in F$, $x\in K_i$ and $y\in K_k$ with
	$i\neq k$, then $wxw^{-1}$ and $y$ have coprime
	finite orders. Corollary~\ref{coprime} therefore gives
	\[
	[wxw^{-1},y]\in\gamma_\omega(G).
	\]
	Thus $\mathcal C\subseteq\gamma_\omega(G)$.

	For every $i$, we also have
	\[
	D_{i,n}\leq\gamma_{n+1}(G)  ,  n   \in \mathbb{N} .
	\]
	Indeed, $D_{i,0}=K_i\leq G=\gamma_1(G)$.
	Suppose that the inclusion holds for $n$.
	Every generator of $D_{i,n+1}$ has the form
	\[
	\varphi_j(a)a^{-1}=[t_j,a],
	\qquad
	a\in A_{j,i}\cap D_{i,n}.
	\]
	Consequently,
	\[
	[t_j,a]\in[G,\gamma_{n+1}(G)]
	=\gamma_{n+2}(G),
	\]
	which proves the induction step. It follows, for each $i \in \{1,...,s\}$, that
	 \[
	D_{i,\infty}\leq\gamma_\omega(G) .
	\]
	Since $\gamma_\omega(G)$ is normal in $G$, we obtain
	\[
	N\leq\gamma_\omega(G).
	\]

	For the reverse inclusion, we will prove that
	  $\tilde{G}=G/N$  is residually nilpotent.
	For each $i$, consider the multiple HNN-extension
	\[
	G_i=
	\left\langle
	K_i,t_1,\dots,t_r
	\ \middle|\
	t_jat_j^{-1}=\varphi_j(a),\quad
	a\in A_{j,i},\quad 1\leq j\leq r
	\right\rangle,
	\]
	and put
	\[
	  \tilde{G_i} =G_i/(D_{i,\infty})^{G_i}.
	\]
	Applying Theorem~\ref{thm:graph-p-residual} to the
	graph of groups with the single vertex group $K_i$
	and the attaching maps $\varphi_j|_{A_{j,i}}$ gives
	\[
	(N_{p_i})_\omega(G_i)=(D_{i,\infty})^{G_i}.
	\]
	Hence   $\tilde{G_i}$  is a residually finite
	$p_i$-group and, in particular, residually nilpotent.

	 We continue to use the same notation for the images
	of the generators in   $\tilde{G}$.
	The relations imposed by $\mathcal C$ imply
	\[
	[uxu^{-1},vyv^{-1}]=1
	\]
	for all $u,v\in F$, $x\in K_i$ and $y\in K_k$
	with $i\neq k$. 	
	  Every element $g \in \tilde{G}$  can be written 	\[
	g=wU_1\cdots U_s,
	\]
	where $w$ is a word in the stable letters and each
	$U_i$ is a product of elements   $u x u^{-1}, u\in F, x\in K_i$.
	Let $1\neq g\in \tilde{G}$  and choose such an expression with $w$ freely reduced.
	 If $w\neq 1$, we consider the epimorphism 
	\[\psi: 
	\tilde{G}\longrightarrow F,
	\]
	which kills every element of $K$. Then $\psi(g)\neq 1$ and 
	since  free groups are residually nilpotent,   the result follows.

	Suppose now that $w=1$. Then  the expression for $g$ becomes
	\[
	g=U_1\cdots U_s.
	\]
	Since $g\neq 1$, there exists an index   $j$ such that
	$U_j\neq 1$ in $\tilde{G}$.   We consider now the epimorphism
	 \[
	  \theta_j:\tilde{G}\longrightarrow\tilde{G_j}
	 \]
	  by preserving the stable letters, sending each
	element of $K_j$ to its natural image in
	$\tilde{G_j}$, and killing every $K_k$ with
	$k\neq j$. It is well defined, since it kills $\mathcal C$ and every $D_{k,\infty}$. Since $\theta_j$ maps the natural image of $\tilde{G_j}$ in $\tilde{G}$, which contains $U_j$, isomorphically onto $\tilde{G_j}$, we have
\[
\theta_j(g)=\theta_j(U_j)\neq 1.
\] 
	  Since $\tilde{G_j}$ is residually nilpotent,   the desired result follows. Thus we  have proved that   $\tilde{G}$  is residually nilpotent.
	Consequently,
	\[
	\gamma_\omega(G)\leq N.
	\]
	Together with the reverse inclusion established
	above, this yields
	\[
	\gamma_\omega(G)
	=
	\left(
	\mathcal C\cup\bigcup_{i=1}^{s}D_{i,\infty}
	\right)^G.
	\]\end{proof}

As a consequence, we obtain a criterion for residual nilpotence of multiple HNN-extensions of finite abelian groups.
\begin{corollary}\label{thm:multiple-abelian-residually-nilpotent}
	Let $G$, $K=K_1\times\cdots\times K_s$, $A_{j,i}$, $B_{j,i}$ and $D_{i,\infty}$ be as in Theorem~\ref{thm:multiple-abelian-nilpotent-residual}. Then $G$ is residually nilpotent if and only if both of the following conditions hold:
	\begin{enumerate}
		\item There exists a prime $p$ such that
		\[
		[K:A_j]=[K:B_j]=p^{m_j}  ,  j   \in \{1,..., r  \}
		 \]
		for some integers $m_j\geq 0$.

		\item $D_{i,\infty}=1$ for every   $i \in \{1,...,s\}$.
	\end{enumerate}
\end{corollary}

\begin{proof}
	By Theorem~\ref{thm:multiple-abelian-nilpotent-residual}, $G$ is residually nilpotent if and only if every element of $\mathcal C$ is trivial and $D_{i,\infty}=1$ for every $i$. It therefore suffices to show that every element of $\mathcal C$ is trivial if and only if condition~(1) holds.

	Since each $\varphi_j$ preserves element orders, $A_j=\prod_{i=1}^{s}A_{j,i}$, $B_j=\prod_{i=1}^{s}B_{j,i}$ and $\varphi_j(A_{j,i})=B_{j,i}$. In particular, $[K:A_j]=\prod_{i=1}^{s}[K_i:A_{j,i}]$ and $[K_i:A_{j,i}]=[K_i:B_{j,i}]$, and each factor $[K_i:A_{j,i}]$ is a power of $p_i$. Thus condition~(1) holds precisely when at most one primary component has a proper associated subgroup for any of the stable letters. If every associated subgroup is the whole of $K$, all the indices are $1$ and any prime $p$ may be chosen.

	Assume first that condition~(1) holds. After renumbering the primary components, we may suppose that $A_{j,i}=B_{j,i}=K_i$ for $1\leq j\leq r$ and $2\leq i\leq s$. For every $i\geq 2$, each stable letter $t_j$ normalizes $K_i$, because $\varphi_j|_{K_i}$ is an automorphism of $K_i$. Moreover, $K$ centralizes $K_i$. Hence $K_i$ is normal in $G$ for $i\geq 2$. Now let $w\in F$, $x\in K_i$ and $y\in K_k$ with $i\neq k$. If $i\geq 2$, then $wxw^{-1}\in K_i$ commutes with $y$. If $i=1$, then $k\geq 2$, so $w^{-1}yw\in K_k$ commutes with $x$, and hence $[wxw^{-1},y]=w[x,w^{-1}yw]w^{-1}=1$. Thus every element of $\mathcal C$ is trivial.

	Conversely, suppose that condition~(1) fails. By the index factorization above, there exist distinct indices $i,k$ and stable-letter indices $j,\ell$ such that $A_{j,i}<K_i$ and $A_{\ell,k}<K_k$. We distinguish two cases.

	If $j\neq\ell$, choose $x\in K_i\setminus A_{j,i}$ and $y\in K_k\setminus A_{\ell,k}$. Since $x\in K_i$ and $y\in K_k$, these choices imply $x\notin A_j$ and $y\notin A_\ell$. Consider $c=[t_jxt_j^{-1},t_\ell yt_\ell^{-1}]$. With our commutator convention, its expanded form is
	\[
	c=
	t_jxt_j^{-1}
	t_\ell yt_\ell^{-1}
	t_jx^{-1}t_j^{-1}
	t_\ell y^{-1}t_\ell^{-1}.
	\]
	This is a reduced HNN word. Indeed, the subwords $t_jx^{\pm 1}t_j^{-1}$ and $t_\ell y^{\pm 1}t_\ell^{-1}$ are not pinches, by the choices of $x$ and $y$, and adjacent stable letters coming from different displayed blocks have distinct indices. Britton's lemma (see \cite{Britton}) therefore gives $c\neq 1$. Since $c=t_\ell\,[wxw^{-1},y]\,t_\ell^{-1}$ with $w=t_\ell^{-1}t_j\in F$, the element $[wxw^{-1},y]$ of $\mathcal C$ is nontrivial.

	If $j=\ell$, then $B_{j,k}<K_k$ as well, since $|A_{j,k}|=|B_{j,k}|$. Choose $x\in K_i\setminus A_{j,i}$ and $y\in K_k\setminus B_{j,k}$, and consider the element
	\[
	c=[t_jxt_j^{-1},y]
	=t_jxt_j^{-1}yt_jx^{-1}t_j^{-1}y^{-1}
	\]
	of $\mathcal C$. Here $x^{\pm 1}\notin A_j$ and $y\notin B_j$, so this word is reduced, and Britton's lemma again gives $c\neq 1$.

	In both cases $\mathcal C$ contains a nontrivial element, which completes the proof.
\end{proof}
\begin{remark}
Condition~(1) is equivalent to requiring that, for all
	but at most one index $i$,
	\[
	A_{j,i}=B_{j,i}=K_i
	\qquad\text{for every }1\leq j\leq r.
	\]
\end{remark}

\subsection{General graphs of groups}
Let $(\mathcal{G}, \Gamma)$ be a finite connected graph of groups with finite abelian vertex groups. We fix a spanning tree $T$ and an orientation $E^{+}(\Gamma)$, and let $E_{0}=E^{+}(\Gamma)\setminus E^{+}(T)$ and $G=\pi_{1}(\mathcal{G},\Gamma,T)$. Let also $\mathcal{P}$ be the set of all primes dividing the order of vertex groups. For each $p \in \mathcal{P}, v \in V(\Gamma), e \in E(\Gamma)$, we denote by $G_{v,p}$ and $G_{e,p}$ the $p$-components of $G_{v}$ and $G_{e}$, respectively. Since the monomorphisms from the edge groups to the vertex groups restrict to monomorphisms between the corresponding $p$-components, we can form the graph of groups $(\mathcal{G}_{p},\Gamma)$ whose vertex groups are the finite abelian $p$-groups $G_{v,p}$, and let $G_{p}=\pi_{1}(\mathcal{G}_{p},\Gamma,T)$. Let now $P_{p}$ be the abelian pushout of the groups $G_{v,p}$ along $T$, $\iota_{v,p}: G_{v,p} \longrightarrow P_{p}$ be the natural embeddings, and $\Lambda_{p}$ be the associated multiple HNN-extension of $P_{p}.$ We denote by $D_{\infty,p}$ the stabilized subgroup of the descending sequence in $P_{p}$, as defined in Theorem~\ref{thm:graph-p-residual}, $N_{v,p}=\iota_{v,p}^{-1}(D_{\infty,p})\leq G_{v,p}$ and $\displaystyle R_{p}=\bigcup_{v \in V(\Gamma)}N_{v,p}$. By Theorem~\ref{thm:graph-p-residual}, for each $p \in \mathcal{P}, v \in V(\Gamma)$, we have that
\[D_{\infty,p}=\langle\iota_{v,p}(N_{v,p}): v\in V(\Gamma)\rangle\]
\[(N_{p})_{\omega}(G_{p})=R_{p}^{G_{p}} \text{ and } (N_{p})_{\omega}(G_{p})\cap G_{v,p}=N_{v,p}\]
Also, we denote by $\mathcal{C}$ the set of all commutators of the form $[wxw^{-1},y]$, where $x \in G_{v,p},y\in G_{v',q}, v,v' \in V(\Gamma)$,  $p,q \in \mathcal{P}$ with $p \neq q$, and $w$ is a word in the generators $t_{e}, e \in E_{0}$.
\begin{theorem}\label{thm:graph-abelian-residual}
Let $(\mathcal{G}, \Gamma)$ be a finite connected graph of groups with finite abelian vertex groups with the above notation. Then,  
\[\gamma_{\omega}(G)=\Bigg(\mathcal{C}\cup \bigcup_{p \in \mathcal{P}}R_{p}\Bigg)^{G}\]
Moreover, $\gamma_{\omega}(G)\cap G_{v}=\displaystyle \prod_{p \in \mathcal{P}} N_{v,p}$, for each $v \in V(\Gamma)$.
\end{theorem} 
\begin{proof}
We denote by $N$ the normal closure of $\mathcal{C}\cup \bigcup_{p \in \mathcal{P}}R_{p}$ in $G$. We will first prove that $N\leq \gamma_{\omega}(G)$. By Corollary~\ref{coprime}, $\mathcal{C}\subseteq \gamma_{\omega}(G)$, so we will prove now that $M_{p}:=R_{p}^{G}\leq \gamma_{\omega}(G)$, for each $p \in \mathcal{P}$. We fix a prime number $p \in \mathcal{P}$. We consider the quotient group $\overline{G}_{p}=G/[M_{p},G]$ and we write $\overline{g}$ for the image of $g \in G$ in $\overline{G}_{p}$. Thus, $\overline{M}_{p}$ is central and since each element of $M_{p}$ can be written as a product of conjugates of elements in $N_{v,p}$, we have that $\overline{M}_{p}=\langle \overline{N}_{v,p}:v \in V(\Gamma)\rangle$. Let $e \in E(\Gamma)$ and $c \in G_{e,p}$ such that $f_{\alpha(e)}(c) \in N_{\alpha(e),p}$. Then, $\overline{f_{\alpha(e)}(c)}=\overline{f_{\omega(e)}(c)}$, since $\overline{M}_{p}$ is central and $f_{\omega(e)}(c) \cdot \big(f_{\alpha(e)}(c)\big)^{-1}=\big[t_{e},f_{\alpha(e)}(c)\big]$. For every edge $e\in E(T)$ we have
$f_{\alpha(e)}^{-1}(N_{\alpha(e),p})=f_{\omega(e)}^{-1}(N_{\omega(e),p})$,
since $N_{v,p}=\iota_{v,p}^{-1}(D_{\infty,p})$ and
$\iota_{\alpha(e),p}\circ f_{\alpha(e)}=\iota_{\omega(e),p}\circ f_{\omega(e)}$ on $G_{e,p}$.
We denote this common subgroup of $G_{e,p}$ by $N_{e,p}$.
Lemma~\ref{lem:abelian-pushout}(b), applied successively along $T$ as in the proof of
Proposition~\ref{prop:general-graph-residually-p}, shows that
$D_{\infty,p}=\langle\iota_{v,p}(N_{v,p}): v\in V(\Gamma)\rangle$ is naturally the abelian
pushout of the groups $N_{v,p}$ along the groups $N_{e,p}$, $e\in E(T)$.
The maps $N_{v,p}\to\overline{M}_{p}$, $x\mapsto\overline{x}$, agree on these edge
identifications, and $\overline{M}_{p}$ is abelian. Hence the universal
property of the abelian pushout gives an epimorphism
\[\theta_{p}: D_{\infty,p} \longrightarrow \overline{M}_{p},\]
with $\theta_{p}(\iota_{v,p}(x))=\overline{x}$, $x \in N_{v,p}$. Let $a \in A_{e,p}\cap D_{\infty,p},e \in E_{0}$, where $A_{e,p}$ is the associated subgroup in $\Lambda_{p}$. Then, $a=\iota_{\alpha(e),p}\big(f_{\alpha(e)}(c)\big)$, for some $c \in G_{e,p}$ and $\varphi_{e,p}(a)=\iota_{\omega(e),p}\big(f_{\omega(e)}(c)\big)\in D_{\infty,p}$. Therefore, 
\[\theta_{p} \big(\varphi_{e,p}(a)a^{-1}\big)=\overline{f_{\omega(e)}(c)} \cdot \overline{f_{\alpha(e)}(c)}\: ^{-1}=1\]
We already know that $D_{\infty,p}$ is generated by the elements $\varphi_{e,p}(a)a^{-1}$ with $a\in A_{e,p}\cap D_{\infty,p}$.
As a consequence, $\overline{M}_{p}=\theta_{p}(D_{\infty,p})=1$, which implies that $M_{p}=[M_{p},G]$. Using this, we have that $M_{p}\leq \gamma_{\omega}(G)$. Finally, as $\gamma_{\omega}(G)$ is normal in $G$, we have $N \leq \gamma_{\omega}(G)$. 

Now, let $\tilde{G}$ be the quotient group $G/N$. We need to show that $\tilde{G}$ is residually nilpotent.  We denote by $F$ the free group generated by the set $\{t_{e}:e \in E_{0}\}$. The relations of $\mathcal{C}$ in $\tilde{G}$ are equivalent with the relations $[\hat{w}x\hat{w}^{-1},\tilde{w}y\tilde{w}^{-1}]$, for any $x \in G_{v,p},y \in G_{v',q}, v,v' \in V(\Gamma), p,q \in \mathcal{P}$ with $p\neq q$, and $\hat{w},\tilde{w}$ are words in the generators $t_{e}, e \in E_{0}$. So, under these relations, each non trivial element $g \in \tilde{G}$ can be written as 
\[g=w U_{p_{1}}\cdot \cdot \cdot U_{p_{s}},\]
where $p_{1},...,p_{s} \in \mathcal{P}$, $w$ is a word in the stable letters and each $U_{p_{i}}$ is a product of elements of the form $uxu^{-1}, u \in F, x \in \langle G_{v,p_{i}}: v \in V(\Gamma)\rangle$. We choose such an expression with $w$ freely reduced. If $w \neq 1$, we consider the homomorphism $\psi: \tilde{G} \longrightarrow F$, by killing all the generators of $\tilde{G}$ of finite order. Then $\psi(g)=w\neq 1$, and since $F$ is residually nilpotent, the desired result follows. In case $w=1,$ we have 
$g=U_{p_{1}} \cdot \cdot \cdot U_{p_{s}}.$ Since $g \neq 1,$ there exists an index $j$ such that $U_{p_{j}}\neq 1$. Since the edge monomorphisms preserve primary components, the projections $G_v\to G_{v,p}$, together with $t_e\mapsto t_e$, define a homomorphism $\rho_p\colon G\to G_p$ for every $p$. As $\rho_{p_j}$ kills $\mathcal C$ and every $R_p$ with $p\neq p_j$, it induces
\[\psi_{j}: \tilde{G} \longrightarrow \tilde{G}_{p_{j}}:=G_{p_{j}}/R_{p_{j}}^{G_{p_{j}}}.\]
Since $\psi_j$ maps the natural image of $\tilde{G}_{p_j}$ in $\tilde{G}$, which contains $U_{p_j}$, isomorphically onto $\tilde{G}_{p_j}$, we have $\psi_j(g)=\psi_j(U_{p_j})\neq 1$. Since  $\tilde{G}_{p_{j}}$ is residually nilpotent, the result follows. Thus, $\tilde{G}$ is residually nilpotent and from this we deduce that $\gamma_{\omega}(G)\leq N$. This and the reversed inclusion yield the desired result. 

Finally, $\prod_{p\in\mathcal P}N_{v,p}\subseteq N\cap G_v=\gamma_\omega(G)\cap G_v$, since $N_{v,p}\subseteq R_p$.
Conversely, let $x=\prod_{p\in \mathcal{P}}x_p\in\gamma_\omega(G)\cap G_v$ with $x_p\in G_{v,p}$.
Then, $\rho_p(x)=x_p$.
Hence $x_p\in\gamma_\omega(G_p)\cap G_{v,p}\subseteq (N_p)_\omega(G_p)\cap G_{v,p}=N_{v,p}$,
as finite $p$-groups are nilpotent, and so $x\in\prod_{p\in \mathcal{P}}N_{v,p}$.
\end{proof}

\section*{Acknowledgements}

The authors used large language models (LLMs) to explore examples and proof strategies, check arguments and references, and revise the exposition. The authors retain full responsibility for the mathematical results, proofs, and references presented in this paper.

\end{document}